\documentclass[10pt,a4paper]{article}

\usepackage{amsmath, amsfonts, amssymb, amsthm}
\usepackage{mathrsfs}
\usepackage{graphicx}
\usepackage{geometry}
\usepackage{float}
\usepackage{fancyhdr}
\usepackage{siunitx}
\usepackage{listings}
\usepackage{caption}
\usepackage{booktabs}
\usepackage{multirow}
\usepackage{array}
\usepackage{adjustbox}
\usepackage{algorithm}
\usepackage{algpseudocode}
\usepackage[dvipsnames]{xcolor}
\usepackage[skip = \baselineskip, indent = 0pt]{parskip}
\usepackage{parskip}
\usepackage{lastpage}
\usepackage{tikz}
\usepackage{pgfplots}
\usepackage{subcaption}
\usepackage{fontspec}
\usepackage{fancyvrb}
\usepackage{blkarray}
\usepackage{mathtools}
\usepackage{xparse}
\usepackage{epigraph}
\usepackage{afterpage}
\usepackage{lettrine}
\usepackage{lmodern}
\usepackage{tabularx}
\usepackage{bookmark}
\usepackage[
  backend = biber,
  style = numeric,
  sorting = ynt
]{biblatex}
\usepackage{enumerate}
\usepackage{hyperref}
\usepackage[capitalize, noabbrev]{cleveref}
\usepackage{alphalph}
\usepackage{authblk}
\nocite{*}

\pgfplotsset{compat = newest}
\usepgfplotslibrary{statistics}
\usepgfplotslibrary{groupplots}

\usetikzlibrary{shapes, arrows, positioning, calc}

\tikzstyle{block} = [draw, rectangle, minimum width = 3em, minimum height = 3em]
\tikzstyle{sum} = [draw, circle, node distance = 1.5cm]
\tikzstyle{mult} = [draw, regular polygon, regular polygon sides = 3, shape border rotate = -90, node distance = 1cm, inner sep = 1mm, outer sep = 0mm, text width = 1em]
\tikzstyle{multiso} = [draw, isosceles triangle, node distance = 1cm, inner sep = 1mm, outer sep = 0mm, text width = 1em]
\tikzstyle{input} = [coordinate]
\tikzstyle{output} = [coordinate]

\makeatletter
\pgfplotsset{
  auto title/.style={
    title = (\alphalph{\pgfplots@group@current@plot}),
    font = \scriptsize
  }
}
\makeatother

\makeatletter
\def\thickhrulefill{\leavevmode \leaders \hrule height 1ex \hfill \kern \z@}
\def\@makechapterhead#1{%
  \vspace*{10\p@}%
  {\parindent \z@ \centering \reset@font
        \thickhrulefill\quad
        {\scshape \@chapapp{} \thechapter}
        \quad \thickhrulefill
        \par\nobreak
        \vspace*{10\p@}%
        \interlinepenalty\@M
        \hrule
        \vspace*{10\p@}%
        \Huge \bfseries #1\par\nobreak
        \par
        \vspace*{10\p@}%
        \hrule
    \vskip 100\p@
  }}
\def\@makeschapterhead#1{%
  \vspace*{10\p@}%
  {\parindent \z@ \centering \reset@font
        \thickhrulefill
        \par\nobreak
        \vspace*{10\p@}%
        \interlinepenalty\@M
        \hrule
        \vspace*{10\p@}%
        \Huge \bfseries #1\par\nobreak
        \par
        \vspace*{10\p@}%
        \hrule
    \vskip 100\p@
  }}

  \makeatletter

  \newcommand\backmatter{%
    \if@openright
      \cleardoublepage
    \else
      \clearpage
    \fi
     }
  
\makeatother



\hypersetup{
    pdfencoding = auto,
    psdextra,
    colorlinks = true,
    linkcolor = Magenta,
    filecolor = Green,
    urlcolor = Cyan,
    citecolor = Cyan,
    pdftitle = {Limitations of the Montgomery-Odlyzko Method},
    pdfauthor = {Rishav Chakraborty}
}

\newcommand\numberthis{\addtocounter{equation}{1}\tag{\theequation}}

\theoremstyle{definition}
\newtheorem{definition}{Definition}[section]
\newtheorem{notation}[definition]{Notation}

\newtheorem{remark}[definition]{Remark}
\theoremstyle{plain}
\newtheorem{theorem}[definition]{Theorem}

\newtheorem{lemma}[definition]{Lemma}
\newtheorem{cor}[definition]{Corollary}

\crefrangeformat{axiom}{axioms #3#1#4 to #5#2#6}
\crefalias{problem}{equation}
\crefname{problem}{problem}{problems}
\Crefname{problem}{Problem}{Problems}
\creflabelformat{problem}{#2\textup{(#1)}#3}
\crefname{theorem}{Theorem}{Theorems}
\crefname{cor}{Corollary}{Corollaries}
\algdef{SE}{Begin}{End}{\textbf{Begin}}{\textbf{End}}

\newcommand*{\N}{\mathbb{N}}
\newcommand*{\NZ}{\mathbb{N}_0}

\newcommand*{\R}{\mathbb{R}}

\newcommand*{\C}{\mathbb{C}}

\newcommand*{\defeq}{\coloneqq}
\newcommand*{\divides}{\mid}

\def\DefaultIndex{n}
\def\DefaultLower{1}
\def\DefaultUpper{\infty}
\def\AddSubscript{1}
\def\DefaultAddSubscript{\AddSubscript}
\NewDocumentCommand{\seq}{ O{\DefaultIndex} O{\DefaultAddSubscript} O{\DefaultLower} O{\DefaultUpper} m }{\left\{ \if#2\AddSubscript {#5}_{#1} \else {#5} \fi \right\}_{#1 = #3}^{#4}}
\def\OptSymbol{*}
\newcommand*{\opt}{^\OptSymbol}

\DeclareMathOperator{\sinc}{sinc}

\DeclareMathOperator{\sgn}{sgn}

\begin{document}
\title{\LARGE\bf On the Limitations of the Montgomery-Odlyzko Method for the Riemann Zeta Function}
\author{Rishav Chakraborty}
\affil{{\small Department of Electrical Engineering\\Indian Institute of Technology Kharagpur, Kharagpur, India.}}
\date{}
\maketitle
\begin{abstract}
    Assuming the Riemann hypothesis, we prove that the Montgomery-Odlyzko method cannot find consecutive pairs of non-trivial zeros of the Riemann \(\zeta\) function separated by at most \(0.508157\) times the average gap or at least \(3.021323\) times the average gap.
\end{abstract}
\section{Introduction}
Let \(\rho = \sigma + i\gamma\) denote a non-trivial zero of the Riemann \(\zeta\) function. Under the Riemann hypothesis (RH), \(\sigma = \frac12\) and \(\gamma\in\R\). Let \(\{\gamma_n\}_{n = 1}^\infty\) be the monotonically increasing sequence of ordinates of the non-trivial zeros of \(\zeta\) in the upper half-plane, i.e., \(\gamma_1 > 0\) and for all \(n\in\N\), \(\gamma_{n + 1}\geq\gamma_n\). Let \(\NZ\defeq\N\cup\{0\}\) and define the zero-counting function \(N:(0, \infty)\to\NZ\) for \(T > 0\), by \(N(T)\defeq\sum_{0 < \gamma\leq T}1\). It is well-known \cite{riemann-1859,riemann-1859:edwards} that as \(T\to \infty\), we have
\begin{equation}
    \label{eqn:RiemannvonMangoldt}
    N(T) = \frac{T}{2\pi}\log\frac{T}{2\pi e} + O(\log T).
\end{equation}
which is known as the Riemann--von Mangoldt formula \cite[Theorem~9.4]{titchmarsh-1986}. In particular, the average spacing between the zeros up to ordinate \(T\) is
\begin{equation}
    \frac{T}{N(T)}\sim\frac{2\pi}{\log T}.
\end{equation}
This motivates us to normalize the gaps between two consecutive zeros \(\gamma_n\) and \(\gamma_{n + 1}\) by \(\frac{2\pi}{\log \gamma_n}\) and define
\begin{equation}
    r_n\defeq \frac{(\gamma_{n + 1} - \gamma_n)\log\gamma_n}{2\pi},
\end{equation}
with \(\mu\defeq\liminf_{n\to\infty}r_n\) and \(\lambda\defeq\limsup_{n\to\infty}r_n\). It is conjectured \cite{conrey-1986} that \(\mu = 0\) and \(\lambda = \infty\), i.e., the gaps can get arbitrarily small or large compared to the average gap. The conjecture that \(\mu = 0\) follows from Montgomery's pair correlation conjecture \cite{montgomery-1973,bui-2010}. Furthermore, due to an observation by Freeman J. Dyson, it is conjectured that the non-trivial zeros of \(\zeta\) behave asymptotically like the eigenvalues of large random matrices from the Gaussian Unitary Ensemble \cite{bui-2010}, which leads to the conjecture that \(\lambda = \infty\).

Selberg \cite{selberg-1947} remarked in 1946 that \(\mu < 1 < \lambda\) follows unconditionally. Assuming the Riemann hypothesis, Montgomery and Odlyzko \cite{montgomery-1984} proved that \(\mu < 0.5179\) and \(\lambda > 1.9799\), Conrey et al. \cite{conrey-1984}  proved that \(\mu < 0.5172\) and \(\lambda > 2.337\), and remarked in a note added in the proof stage that they could show \(\lambda > 2.68\) through a more complicated argument. Bui et al. \cite{bui-2010} proved that \(\mu < 0.5155\) and \(\lambda > 2.6950\), Feng and Wu \cite{feng-2012} proved that \(\mu < 0.515398\) and \(\lambda > 2.73272\), Preobrazhenski{\u\i} \cite{preobrazhenskii-2016} proved that \(\mu < 0.515396\) and \(\lambda > 2.7328\). Recently, assuming the Riemann hypothesis, Inoue \cite{inoue-2026-small-gaps} proved that \(\mu < 0.50895\), Bondarenko and Heap \cite{bondarenko-2026} proved that \(\mu\leq \frac12\), and Durkan and Pearce-Crump \cite{durkan-2026} proved that \(\lambda > 3.63846723\). Until the recent work by Inoue \cite{inoue-2026-small-gaps}, these previous developments used the Montgomery-Odlyzko method \cite{montgomery-1984} which uses a Dirichlet polynomial to select the non-zero values of the zero-counting function of \(\zeta\) in a short interval. The focus of this method is to optimize the coefficients of this Dirichlet polynomial.

Conrey et al. \cite{conrey-1984} proved in 1984 that the Montgomery-Odlyzko method cannot capture zeros closer than half of the average spacing, and farther than \(6.2\) times the average spacing. They mention in a note added in proof that the \(6.2\) may be replaced by \(3.74\). It was proved by Goldston et al. \cite{goldston-2023} that the Montgomery-Odlyzko method, regardless of the choice of these coefficients, cannot find consecutive pairs of non-trivial zeros closer than \(0.5042\) times the average gap. Inoue et al. \cite{inoue-2026} improved these bounds on the limitations of the Montgomery-Odlyzko method to \(0.508\) times the average gap for small gaps and \(3.022\) times the average gap for large gaps.

We would also like to mention that the method used by Hall \cite{hall-2005} to prove that \(\lambda > 0.6306\) and its subsequent modification by Bui and Milinovich \cite{bui-milinovich-2018} to prove that \(\lambda > 3.18\) are different and are not affected by these limitations. In fact, as one may observe, the latter has already surpassed the limitation of the Montgomery-Odlyzko method for large gaps.

The question of whether \(\mu < \frac12\) is particularly interesting due to the relation with Landau-Siegel zeros \cite{conrey-iwaniec-2002}; more precisely, in the presence of Landau-Siegel zeros, there exist long runs of non-trivial zeros of \(\zeta\) where the spacing is no smaller than half of the average spacing. Interestingly, Bondarenko and Heap \cite{bondarenko-2026-siegel-zeros} recently proved that, under RH, the existence of an infinite family of Landau-Siegel zeros implies that \(\mu < 0.4733\).

We provide an alternative proof that, assuming the Riemann hypothesis, the Montgomery-Odlyzko method cannot find consecutive pairs of non-trivial zeros with gaps at most \(0.508157\) times the average gap or at least \(3.021323\) times the average gap (\cref{thm:MainTheorem}).

\begin{remark}
    We note that our method is a modification of \cite{goldston-2023} while the method in \cite{inoue-2026} adapts Soundararajan's method \cite{soundararajan-2008}.
\end{remark}

\section{The Montgomery-Odlyzko method}
Let \(T \geq 2\) be sufficiently large, and for some \(\delta\in(0, 1)\), define \(y\defeq T^{1 - \delta}\). Let \(\{a_n\}_{1\leq n\leq y}\subseteq\C\), and for some \(c > 0\), define \(\varepsilon\defeq \frac{2\pi c}{\log T}\), and let \(n_\varepsilon:(0, \infty)\to\NZ\) be the zero-counting function in the closed interval of length \(\varepsilon\) centered at \(t\in[T, 2T]\), i.e.,
\begin{equation}
    n_\varepsilon(t)\defeq\sum_{\gamma\in[t - \frac\varepsilon 2, t + \frac\varepsilon 2]}1.
\end{equation}
Consider the Dirichlet polynomial \(A(t)\defeq\sum_{k\leq y}a_kk^{-it}\) and define
\begin{equation}
    H(c)\defeq\frac{\int_T^{2T}n_\varepsilon(t)|A(t)|^2dt}{\int_T^{2T}|A(t)|^2dt}.
\end{equation}
One may observe that under the Riemann hypothesis, if for some \(c > 0\) and \(\{a_n\}_{1\leq n\leq y}\subseteq\C\), we have \(H(c) > 1\), then \(\mu < c\) and if we have \(H(c) < 1\), then \(\lambda > c\). Montgomery and Odlyzko \cite{montgomery-1984} showed using the Guinand-Weil explicit formula that we have \(H(c)\sim h(c)\) as \(T\to\infty\) where
\begin{equation}
    h(c)\defeq c - \frac{\Re\sum_{nk\leq y}a_k\overline{a_{nk}}g(n)\frac{\Lambda(n)}{\sqrt{n}}}{\sum_{k\leq y}|a_k|^2},
\end{equation}
where
\begin{equation}
    g(n)\defeq \frac{2\sin\left(\frac{\pi c\log n}{\log T}\right)}{\pi \log n}.
\end{equation}

\section{The limitations of the Montgomery-Odlyzko method}
\begin{definition}
    Let the function \(\sinc:\R\to\R\) be defined for all \(x\in\R\) by
    \begin{equation}
        \sinc(x)\defeq\begin{cases}
            \frac{\sin(x)}{x},\quad&\text{if }x\neq 0\\
            1,\quad&\text{if }x = 0.
        \end{cases}
    \end{equation}
\end{definition}
Note that
\begin{equation}
    g(n) = \frac{2c}{\log T}\sinc(\pi ct_n),
\end{equation}
where \(t_n\defeq\frac{\log n}{\log T}\).
First, we introduce the substitution \(a_k\mapsto\frac{a_k}{\sqrt{k}}\), which results in the expression
\begin{equation}
    h(c) = c - \frac{\Re\sum_{kn\leq y}a_k\overline{a_{kn}}g(n)\frac{\Lambda(n)}{kn}}{\sum_{k\leq y}\frac{|a_k|^2}{k}}.
\end{equation}
Clearly,
\begin{equation}
    \label{eq:AbsoluteValueInequality}
    c - \frac{S}{\sum_{k\leq y}\frac{|a_k|^2}{k}}\leq h(c)\leq c + \frac{S}{\sum_{k\leq y}\frac{|a_k|^2}{k}}
\end{equation}
where
\begin{equation}
    S\defeq\sum_{kn\leq y}|a_ka_{kn}||g(n)|\frac{\Lambda(n)}{kn}.
\end{equation}
\begin{remark}
    Note that the inequalities in \cref{eq:AbsoluteValueInequality} are tight for large \(T\). To see this, consider the twist \(a_k\mapsto \varsigma(k)a_k\) for \(2\leq k\leq y\), where \(\varsigma:\N\to\{-1, 1\}\) is a completely multiplicative function defined for a prime \(p\) by \(\varsigma(p) = \sgn(g(p))\) for the left inequality, and by \(\varsigma(p) = -\sgn(g(p))\) for the right inequality, where we define \(\sgn(0)\defeq 1\). The primes would contribute to the sign while the contributions of the higher powers of primes would vanish as \(T\to\infty\) due to the fact that \(\sum_{p, j\geq 2}{\Lambda(p^j)/p^{j}} < \infty\).
\end{remark}

Goldston et al. \cite{goldston-2023} then use the fact that for all \(n\in\N\), \(|g(n)|\leq \frac{2c}{\log T}\). However, this inequality is not tight, especially for \(t_n\) close to \(1\). We instead deal with \(\sinc\) exactly.
\begin{definition}
    For some \(\varepsilon > 0\), \(T\geq 2\), \(\delta\in(0, 1)\), \(M, c > 0\), and \(\{a_n\}_{1\leq n\leq y}\subseteq\C\), define the function \(f_\varepsilon:\N\to\R\) for all \(n\in\N\) by \(f_\varepsilon(n)\defeq \sinc^2(\pi ct_n) + \varepsilon|\sinc(\pi ct_n)|\), and let
    \begin{align}
        \label{eqn:S1Definition}
        S_1&\defeq \frac{c}{2M\log T}\sum_{kn\leq y}\frac{|a_k|^2}{k}f_\varepsilon(n)\frac{\Lambda(n)}{n},\\
        \label{eqn:S2Definition}
        S_2&\defeq \frac{2Mc}{\log T}\sum_{k\leq y}\frac{|a_k|^2}{k}\log k.
    \end{align}
\end{definition}
\begin{lemma}
    \label{lemma:S1S2Inequality}
    For \(T\geq 2\), \(\delta\in(0, 1)\), \(M, c, \varepsilon > 0\), and \(\{a_n\}_{1\leq n\leq y}\subseteq\C\) we have \(S\leq S_1 + S_2\).
\end{lemma}
\begin{proof}
    Let \(\{\alpha_n\}_{1\leq n\leq y}\), and \(\{\beta_n\}_{1\leq n\leq y}\) be defined for all \(1\leq n\leq y\) by
    \begin{subequations}
        \begin{align}
            \alpha_n\defeq \frac{|\sinc(\pi ct_n)| + \varepsilon}{4M},\\
            \beta_n\defeq \frac{M}{|\sinc(\pi ct_n)| + \varepsilon}.
        \end{align}
    \end{subequations}
    Note that for all \(1\leq n\leq y\), we have \(\alpha_n, \beta_n > 0\), and \(4\alpha_n\beta_n = 1\). Hence \(|a_ka_{kn}|\leq \alpha_n|a_k|^2 + \beta_n|a_{kn}|^2\) for all \(1\leq k, n\leq y\). Using this fact, we get \(S\leq S_1' + S_2'\), where
    \begin{subequations}
        \begin{align*}
            \label{eqn:S1Expression}
            S_1'&\defeq \sum_{kn\leq y}\alpha_n|a_k|^2|g(n)|\frac{\Lambda(n)}{kn} = \frac{c}{2M\log T}\sum_{kn\leq y}\frac{|a_k|^2}{k}\left(\sinc^2(\pi ct_n) + \varepsilon|\sinc(\pi ct_n)|\right)\frac{\Lambda(n)}{n} = S_1,\numberthis\\
            \label{eqn:S2Expression}
            S_2'&\defeq \sum_{kn\leq y}\beta_n|a_{kn}|^2|g(n)|\frac{\Lambda(n)}{kn}\\
            &\leq \frac{2Mc}{\log T}\sum_{kn\leq y}\frac{|a_{kn}|^2}{kn}\Lambda(n) = \frac{2Mc}{\log T}\sum_{m\leq y}\frac{|a_m|^2}{m}\sum_{n\divides m}\Lambda(n) = \frac{2Mc}{\log T}\sum_{k\leq y}\frac{|a_k|^2}{k}\log k = S_2,\numberthis
        \end{align*}
    \end{subequations}
    using the elementary identity that \(\sum_{n\divides m}\Lambda(n) = \log m\). This completes the proof.
\end{proof}
\begin{remark}
    If \(c\in(0, 1)\), one may simply put \(\varepsilon = 0\) in the proof of \cref{lemma:S1S2Inequality} since \(\sinc(\pi ct_n) > 0\) for all \(1\leq n\leq y\). For working with small gaps, this is sufficient. However, for \(c > 1\), i.e., for working with large gaps, one needs to have \(\varepsilon > 0\) for \(\beta_n\) to be well-defined for all \(1\leq n\leq y\).
\end{remark}
\begin{remark}
    In the proof of \cref{lemma:S1S2Inequality}, one may observe that the inequality in \cref{eqn:S2Expression} becomes tight as \(\varepsilon\to 0^+\).
\end{remark}
\begin{definition}
    For \(x\geq 0\), let
    \begin{align}
        \psi(x)\defeq\int_0^x\sinc^2(u)du,\\
        \eta(x)\defeq\int_0^x|\sinc(u)|du.
    \end{align}
\end{definition}
\begin{notation}
    Let \([a, b]\subseteq\R\) and \(f:[a, b]\to\R\). We denote the total variation of \(f\) on \([a, b]\) by \(V_{[a, b]}(f)\).
\end{notation}
\begin{lemma}
    \label{lemma:S1Asymptotics}
    For \(T \geq 2\) sufficiently large, \(\delta\in(0, 1)\), \(M, c > 0\), \(\varepsilon\in(0, 1]\), and \(\{a_n\}_{1\leq n\leq y}\subseteq\C\), we have
    \begin{equation}
        S_1 = \sum_{k\leq y}\frac{|a_k|^2}{k}\left(\frac{1}{2\pi M}\left(\psi\left(\pi ct_{y/k}\right) + \varepsilon\eta\left(\pi ct_{y/k}\right)\right) + O_{M, c}\left(\frac{1}{\log T}\right)\right).
    \end{equation}
\end{lemma}
\begin{proof}
    For \(1\geq x\leq y\), consider the elementary relation \(L(x)\defeq\sum_{n\leq x}\frac{\Lambda(n)}{n} = \log x + E(x)\), with \(C\defeq\sup_{x\geq 1}|E(x)| < \infty\) and define
    \begin{equation}
        F_\varepsilon(x)\defeq \int_1^x f_\varepsilon(u)dL(u) = \int_1^x\frac{f_\varepsilon(u)}{u}du + \int_1^x f_\varepsilon(u)dE(u).
    \end{equation}
    Since, on \([1, x]\), \(f_\varepsilon\) is continuous and \(E\) is of bounded variations with \(E(1) = 0\), we have, due to Riemann-Stieltjes integration by parts, that
    \begin{equation}
        \int_1^x f_\varepsilon(u) dE(u) = f_\varepsilon(x)E(x) - f_\varepsilon(1)E(1) - \int_1^x E(u)df_\varepsilon(u) = f_\varepsilon(x)E(x) - \int_1^x E(u)df_\varepsilon(u),
    \end{equation}
    and hence
    \begin{equation}
        \left|\int_1^x f_\varepsilon(u)dE(u)\right|\leq C\left(\sup_{u\in[1, x]}f_\varepsilon(u) + V_{[1, x]}(f_\varepsilon)\right).
    \end{equation}
    For \(\tau\in[0, 1]\), define \(\tilde{f}_\varepsilon(\tau)\defeq\sinc^2(\pi c\tau) + \varepsilon|\sinc(\pi c\tau)|\). Note that for \(1\leq x\leq y\), we have \(0\leq t_x\leq t_y\leq 1\), and since the map \(x\mapsto t_x\) is continuous and strictly increasing, the total variation is invariant under this reparameterization. Hence, \(\sup_{u\in[1, x]}f_\varepsilon(u)\leq\sup_{\tau\in[0, 1]}\tilde{f}_\varepsilon(\tau)\), and \(V_{u\in[1, x]}(f_\varepsilon(u))\leq V_{\tau\in[0, 1]}(\tilde{f}_\varepsilon(\tau))\). Let \(U_c\defeq V_{[0, \pi c]}(\sinc) < \infty\) and note that \(V_{[0, 1]}(\tilde{f}_\varepsilon)\leq 2U_c + \varepsilon U_c\). Observe that for \(\varepsilon\in(0, 1]\), we have
    \begin{equation}
        \left|\int_1^x f_\varepsilon(u)dE(u)\right|\leq C\left(\sup_{\tau\in[0, 1]}\tilde{f}_\varepsilon(\tau) + V_{[0, 1]}(\tilde{f}_\varepsilon)\right)\leq C(1 + \varepsilon + (2 + \varepsilon)U_c)\leq C(2 + 3U_c)\ll_c 1.
    \end{equation}
    Now, from \cref{eqn:S1Definition}, we have that
    \begin{equation}
        \begin{aligned}
            S_1 &= \frac{c}{2M\log T}\sum_{k\leq y}\frac{|a_k|^2}{k}F_\varepsilon\left(\frac{y}{k}\right)\\
            &= \sum_{k\leq y}\frac{|a_k|^2}{k}\left(\frac{c}{2M\log T}\int_1^{y/k}\frac{f_\varepsilon(u)}{u}du + O_{M, c}\left(\frac{1}{\log T}\right)\right)\\
            &= \sum_{k\leq y}\frac{|a_k|^2}{k}\left(\frac{1}{2\pi M}\left(\int_0^{\pi ct_{y/k}}\sinc^2(v)dv + \varepsilon\int_0^{\pi ct_{y/k}}|\sinc(v)|dv\right) + O_{M, c}\left(\frac{1}{\log T}\right)\right)\\
            &= \sum_{k\leq y}\frac{|a_k|^2}{k}\left(\frac{1}{2\pi M}\left(\psi(\pi ct_{y/k}) + \varepsilon\eta(\pi ct_{y/k})\right) + O_{M, c}\left(\frac{1}{\log T}\right)\right),
        \end{aligned}
    \end{equation}
    where \(v\defeq \pi ct_u\). This completes the proof.
\end{proof}
The following corollary is immediate from \cref{lemma:S1S2Inequality,lemma:S1Asymptotics}.
\begin{cor}
    \label{cor:SUpperBound}
    For \(T \geq 2\) sufficiently large, \(\delta\in(0, 1)\), \(M, c > 0\), \(\varepsilon\in(0, 1]\), and \(\{a_n\}_{1\leq n\leq y}\subseteq\C\), we have
    \begin{equation}
        S \leq \sum_{k\leq y}\frac{|a_k|^2}{k}\left(2Mct_k + \frac{1}{2\pi M}\psi(\pi ct_{y/k}) + \frac{\varepsilon}{2\pi M}\eta(\pi ct_{y/k}) + O_{M, c}\left(\frac{1}{\log T}\right)\right),
    \end{equation}
    and correspondingly,
    \begin{equation}
        \frac{S}{\sum_{k\leq y}\frac{|a_k|^2}{k}} \leq \max_{1\leq k\leq y}\left\{2Mct_k + \frac{1}{2\pi M}\psi(\pi ct_{y/k}) + \frac{\varepsilon}{2\pi M}\eta(\pi ct_{y/k})\right\} + O_{M, c}\left(\frac{1}{\log T}\right),
    \end{equation}
\end{cor}
\begin{definition}
    For \(M, c > 0\), let \(\mathcal{B}_{M, c}:[0, 1]\to\R\) be defined for all \(\tau\in[0, 1]\) by
    \begin{equation}
        \mathcal{B}_{M, c}(\tau)\defeq 2Mc\tau + \frac{1}{2\pi M}\psi(\pi c(1 - \tau)),
    \end{equation}
    and let \(\mathcal{B}_{M, c}\opt\defeq\max_{\tau\in[0, 1]}\mathcal{B}_{M, c}(\tau)\).
\end{definition}
\begin{lemma}
    For all \(M, c > 0\), we have \(c - \mathcal{B}_{M, c}\opt\leq h(c)\leq c + \mathcal{B}_{M, c}\opt\).
\end{lemma}
\begin{proof}
    Let \(M, c > 0\) and \(T \geq 2\) be sufficiently large. From \cref{cor:SUpperBound}, we have
    \begin{equation}
        \frac{S}{\sum_{k\leq y}\frac{|a_k|^2}{k}} \leq \max_{1\leq k\leq y}\left\{2Mct_k + \frac{1}{2\pi M}\psi(\pi ct_{y/k}) + \frac{\varepsilon}{2\pi M}\eta(\pi ct_{y/k})\right\} + O_{M, c}\left(\frac{1}{\log T}\right),
    \end{equation}
    for all \(\delta\in(0, 1)\), \(\varepsilon\in(0, 1]\), and \(\{a_n\}_{1\leq n\leq y}\subseteq\C\). Hence, using \cref{eq:AbsoluteValueInequality}, we obtain that
    \begin{subequations}
        \begin{align}
            \label{eqn:hRightInequality}
            h(c)&\leq c + \max_{1\leq k\leq y}\left\{2Mct_k + \frac{1}{2\pi M}\psi(\pi ct_{y/k}) + \frac{\varepsilon}{2\pi M}\eta(\pi ct_{y/k})\right\} + O_{M, c}\left(\frac{1}{\log T}\right),\\
            \label{eqn:hLeftInequality}
            h(c)&\geq c - \max_{1\leq k\leq y}\left\{2Mct_k + \frac{1}{2\pi M}\psi(\pi ct_{y/k}) + \frac{\varepsilon}{2\pi M}\eta(\pi ct_{y/k})\right\} + O_{M, c}\left(\frac{1}{\log T}\right).
        \end{align}
    \end{subequations}
    Since the inequalities in \cref{eqn:hRightInequality,eqn:hLeftInequality} hold for every \(\delta\in(0, 1)\) and \(\varepsilon \in(0, 1]\), they also hold for \(\delta = 0\), i.e., \(y = T\), and \(\varepsilon = 0\). Observe that \(t_{y/k} = t_{T/k} = 1 - t_k\), and hence, we obtain that
    \begin{subequations}
        \begin{align}
            \label{eqn:hFinalRightInequality}
            h(c)&\leq c + \max_{1\leq k\leq T}\mathcal{B}_{M, c}(t_k) + O_{M, c}\left(\frac{1}{\log T}\right)\leq c + \max_{\tau\in[0, 1]}\mathcal{B}_{M, c}(\tau) = c + \mathcal{B}\opt_{M, c},\\
            \label{eqn:hFinalLeftInequality}
            h(c)&\geq c - \max_{1\leq k\leq T}\mathcal{B}_{M, c}(t_k) + O_{M, c}\left(\frac{1}{\log T}\right)\geq c - \max_{\tau\in[0, 1]}\mathcal{B}_{M, c}(\tau) = c - \mathcal{B}\opt_{M, c},
        \end{align}
    \end{subequations}
    where the second inequalities in \cref{eqn:hFinalRightInequality,eqn:hFinalLeftInequality} follow by letting \(T\to\infty\), thus completing the proof.
\end{proof}

Let
\begin{subequations}
    \begin{align}
        c_\mu\defeq 0.508157,\quad&M_\mu\defeq 0.454778,\\
        c_\lambda\defeq 3.021323,\quad&M_\lambda\defeq 0.213696.
    \end{align}
\end{subequations}
It is easy to see numerically that
\begin{subequations}
    \begin{align}
        \mathcal{B}\opt_{c_\mu, M_\mu} < 0.4918418&\implies h(c_\mu)\leq c_\mu + \mathcal{B}\opt_{c_\mu, M_\mu} < 0.9999988,\\
        \mathcal{B}\opt_{c_\lambda, M_\lambda} < 2.0213219&\implies h(c_\lambda)\geq c_\lambda - \mathcal{B}\opt_{c_\lambda, M_\lambda} > 1.0000011,
    \end{align}
\end{subequations}
whence, the following theorem is immediate.
\begin{theorem}
    \label{thm:MainTheorem}
    If \(0 < c\leq 0.508157\), we have \(h(c) < 1\), and if \(c\geq 3.021323\), we have \(h(c) > 1\).
\end{theorem}

\emergencystretch 1em
\printbibliography
\end{document}